\documentclass[11pt]{amsart}

\usepackage[a4paper,margin=1.05in]{geometry}
\usepackage{amsmath,amssymb,amsthm,mathtools}
\usepackage[expansion=false]{microtype}
\usepackage[hidelinks]{hyperref}
\usepackage[nameinlink,capitalize]{cleveref}
\usepackage{color}

\numberwithin{equation}{section}
\allowdisplaybreaks

\theoremstyle{plain}
\newtheorem{theorem}{Theorem}[section]
\newtheorem{proposition}{Proposition}[section]
\newtheorem{lemma}{Lemma}[section]

\theoremstyle{definition}

\theoremstyle{remark}
\newtheorem{remark}{Remark}[section]

\newcommand{\C}{\mathbb C}

\DeclareMathOperator{\dist}{dist}

\begin{document}


\title[Interior $C^2$ estimates for complex Monge-Amp\`ere equations]{A new approach to interior estimates for \\ fully nonlinear elliptic equations, II: \\ Complex Monge-Amp\`ere equations}

\author{Jui-Yun Hung, Jiakun Liu and Neil Trudinger}
 
\address{Jui-Yun Hung,
Centre for Mathematics and its Applications, The Australian National University, Canberra, ACT 0200, Australia}
\email{Jui-Yun.Hung@anu.edu.au}
 
\address{Jiakun Liu,
School of Mathematics and Statistics, The University of Sydney, Camperdown, NSW 2006, Australia}
\email{jiakun.liu@sydney.edu.au} 

\address{Neil Trudinger, 
Centre for Mathematics and its Applications, The Australian National University, Canberra, ACT 0200, Australia}
\email{neil.trudinger@anu.edu.au}

\thanks{This research was supported by the Australian Research Council through grants FT220100368 and DP230100499.}



\begin{abstract}
We establish an interior $C^2$ estimate of Pogorelov type for strictly plurisubharmonic solutions of the complex Monge-Amp\`ere equation
$\log\det(u_{j\bar k})=g$ with Dini continuous $g$ and zero boundary values.
The proof is based on a recently developed three-point maximum principle.
\end{abstract}

\date{\today}

\maketitle

 \baselineskip15pt
 \parskip4pt

\section{Introduction}
Let $\Omega$ be a bounded domain in $\C^n$ ($n\ge2$), and let $u\in C^2(\Omega)\cap C(\overline\Omega)$ be a strictly plurisubharmonic solution of the Dirichlet problem for complex Monge-Amp\`ere equations
	\begin{align}\label{CMA}
		\det\left(\frac{\partial^2u}{\partial z^i\partial \bar z^j}\right) &= f \qquad\text{in }\Omega, \\
			u &= 0 \qquad\text{on } \partial\Omega, \nonumber 
	\end{align}
where $f=f(z)$ is a given function in $\Omega$.  
Throughout the paper, we assume that there exist positive constants $\lambda$ and $M$ such that
	\begin{equation}\label{eq:bounds}
 		\det\left(\frac{\partial^2u}{\partial z^i\partial \bar z^j}\right) \ge\lambda>0\quad\text{and}\quad|Du|\le M\qquad\text{in }\Omega.
	\end{equation}
Here $D$ denotes the real gradient.  

The Dirichlet problem \eqref{CMA} has been studied extensively over the past several decades. 
For smooth, strictly positive $f$ on $\overline\Omega$, Caffarelli, Kohn, Nirenberg and Spruck \cite{CKNS} established classical solvability of \eqref{CMA} on smoothly bounded, strongly pseudoconvex domains. 
See also \cite{GL10,TW10} for solvability on Hermitian manifolds with and without boundary, respectively. 
In the degenerate case, Krylov \cite{Kry89} used probabilistic methods to prove that $u\in C^{1,1}(\overline\Omega)$ whenever $f\geq0$ and $f^{1/n}\in C^{1,1}(\overline\Omega)$. More recently, Dinew and Sroka \cite{DS25} gave an analytic proof of Krylov's estimates by adapting the method of Ivochkina, Trudinger and Wang \cite{ITW04} to the complex setting. 
Earlier, when $\Omega=\mathbb{B}$ is the unit ball and $f^{1/n}\in C^{2}(\overline\Omega)$, Bedford and Taylor \cite{BT76} proved that $u\in C^{1,1}_{loc}(\Omega)$. 
Their argument relies on the holomorphic automorphisms of the ball and does not extend directly to general strongly pseudoconvex domains. 

Bedford-Taylor capacity \cite{BT82} underlies the uniform bounds \cite{Kolo98} and H\"older estimates \cite{GKZ08} for $f\in L^p$, $p>1$.
See \cite{WWZ20,WWZ21} for PDE proofs and \cite{GPT} for $L^\infty$ estimates on compact K\"ahler manifolds. 

For applications, it is important to obtain interior estimates without imposing a priori assumptions on boundary regularity. Such estimates can then be applied on sub-level sets of $u$, whose boundary regularity is not known in advance. 
For the real Monge-Amp\`ere equation, Pogorelov's interior second derivative estimate \cite{Po78,GT01} plays a fundamental role in the regularity theory, including Caffarelli's interior estimates \cite{Caf90}. 
A long-standing question is whether an analogous estimate holds in the complex setting under comparable a priori assumptions
(see \cite[Problem~11]{Dell16} and the related questions in \cite{DGZ16}).
Early work in this direction includes that of Schulz \cite{Sch84} and Guan \cite{Gu98}, who employed the methods of Ivochkina and Pogorelov, respectively.
An important contribution was subsequently made by B\l{}ocki \cite{Blo03}, who identified a fundamental difficulty in extending the real-variable arguments to the complex setting.

In this paper, we establish interior $C^2$ estimates of Pogorelov type for the complex Monge-Amp\`ere equation. The proof is based on a recently developed three-point maximum principle. 
In particular, our method does not differentiate the equation and requires only Dini continuity of $g=\log f$. 
More precisely, we assume that 
	\begin{equation}\label{eq:dini}
 		|g(z)-g(z')|\le\delta(|z-z'|)\qquad\text{whenever }[z,z']\subset\Omega,\ |z-z'|\le1,
	\end{equation}
where $\delta$ is continuous and nondecreasing on $[0,1]$, with $\delta(0)=0$ and 
	\begin{equation}\label{Dini-norm} 
		I:=\int_0^1\frac{\delta(t)}t\,dt<\infty. 
	\end{equation}
Our main result is the following. 

\begin{theorem}\label{thm:main}
Let $u$ be a strictly plurisubharmonic solution of \eqref{CMA} satisfying \eqref{eq:bounds}--\eqref{Dini-norm}.   
Then
	\begin{equation}\label{eq:est}
 		|D^2u(z)|\le C\exp\Big[\Big(\frac{C}{|u(z)|}\Big)^{n-1}\Big] \qquad (z\in\Omega),
	\end{equation}
where $C$ depends only on $n$, $\lambda$, $M$ and $I$. 
Moreover, 
	\begin{equation}\label{bdryest}
		|u(z)|\ge\lambda^{1/n}\dist(z,\partial\Omega)^2 \qquad\text{for all }z\in\Omega. 
	\end{equation}
Consequently, for any $\Omega'\Subset\Omega$, the full real Hessian $D^2u$ is bounded on $\Omega'$ in terms only of $n,\lambda,M,I$ and $\dist(\Omega',\partial\Omega)$.
\end{theorem}

The gradient bound in \eqref{eq:bounds} is essential for our Pogorelov's estimate. 
Indeed, Wang and Wang \cite[Corollary~1.4]{WW26} recently gave a negative answer to an open problem of B\l{}ocki \cite[Question~23]{DGZ16} by constructing a continuous plurisubharmonic solution of \eqref{CMA} with $f\equiv1$ on a bounded hyperconvex domain in $\C^2$, which is neither Dini continuous nor in $W^{2,1}_{\mathrm{loc}}(\Omega)$.
Approximating the domain from within by smoothly bounded, strictly pseudoconvex domains shows that \eqref{eq:est} cannot,
in general, hold without an a priori gradient bound.

Theorem \ref{thm:main} also applies when the right-hand side depends on $u$.
Indeed, suppose that
	\[ \log\det\left(\frac{\partial^2u}{\partial z^i\partial \bar z^j}\right)=F(z,u) \qquad\text{in }\Omega, \]
and that
	\[ |F(z,y)-F(z',y')| \leq \delta_0(|z-z'|)+L_u|y-y'| \]
whenever $[z,z']\subset\Omega$, $|z-z'|\le1$ and $y,y'\in u(\Omega)$, where $\delta_0$ is a Dini modulus and $L_u\ge0$.
The gradient bound in \eqref{eq:bounds} then implies that $g(z):=F(z,u(z))$ satisfies \eqref{eq:dini} with
	\[ \delta(r)=\delta_0(r)+L_uMr. \]

\begin{remark}
Our three-point argument can also be adapted to the case where the right-hand side depends on the gradient, namely,
    \[ \log\det(u_{j\bar k})=F(z,u,Du). \]
Suppose that 
	\begin{equation}\label{eq:G}
 		|F(z,y,p)-F(z',y',p')|\le\delta_0(|z-z'|)+L_u|y-y'|+L_p|p-p'|,
	\end{equation}
where $L_u,L_p\ge0$ and $\delta_0$ is a Dini modulus with 
	$ I_0:=\int_0^1\frac{\delta_0(t)}t\,dt<\infty. $
Under the bounds \eqref{eq:bounds}, we can establish that, for every $h_0>0$,
	\begin{equation}\label{eq:est11}
 		|D^2u(z)|\le C\qquad\text{whenever }u(z)\le-h_0,
	\end{equation}
where $C$ depends on $n,\lambda,M,L_u,L_p,I_0$ and $h_0$.
The proof will be given in a subsequent paper.
\end{remark}

\begin{remark}
Further application of the three-point maximum principle to interior estimates
for augmented Hessian equations, under weak convexity conditions,
will be treated in a future paper \cite{HLT3}.
\end{remark}

The estimates \eqref{eq:est} and \eqref{eq:est11} control the full real Hessian without involving the unknown boundary second derivatives of $u$ or imposing any regularity assumption on $\partial\Omega$. This independence is an essential feature of a Pogorelov estimate.
In the context of K\"ahler geometry \cite{Yau78}, Cheng and Yau \cite{CY80} obtained related interior $C^2$ estimates that depend on $|\nabla u|_{g_u}$, where $g_u$ is the K\"ahler metric induced by $u$. 
B\l{}ocki and Dinew \cite{BD11} bounded $\Delta u$ locally for positive $f\in C^{1,1}$ and $u\in W^{2,p}$ with $p>n(n-1)$.
For constant $f$, Chen, Hu and Sheng \cite{CHS2609} recently proved a weighted Pogorelov estimate under an additional structural condition satisfied, in particular, by solutions that are convex in the real variables. Deng, Hu, Huang, Liu, Sheng and Zhang \cite{DHHLSZ} established interior regularity estimates under a quantitative $C^{1,\alpha}$ assumption on $u$, with $\alpha>1-2/n$. 
For $n\geq3$, B\l{}ocki's example \cite{Blo99} shows that this threshold is sharp for local weak solutions. 
For Dini continuous $f>0$, Hu and Sheng \cite{HS26} obtained interior $C^2$ estimates under quadratic growth bounds on $u$ and a distributional lower bound on $\Delta(f^{1/n})$.

A major difficulty in adapting the three-point maximum principle to the complex setting is the lack of convexity of the solution and its sub-level sets. 
To overcome this difficulty, we introduce a new penalty function depending explicitly on the value of the solution at the middle point. 
A suitable reflected variation then yields a strict inequality in the direction of the segment, which, combined with a determinant inequality, leads to the desired contradiction.

This paper is organised as follows. 
In Section~\ref{SS2}, we introduce the three-point comparison function and reduce the desired Hessian estimate to its non-positivity. 
In Section~\ref{SS3}, we derive the variational inequalities needed to exclude positive interior maxima and complete the proof of Theorem~\ref{thm:main}. 
In Section~\ref{SS4}, we construct the auxiliary functions used in the penalty and establish their required properties. 
Finally, the appendix provides a determinant inequality used in the variational argument.

\subsection*{Notation}
We identify $\mathbb C^n$ with $\mathbb R^{2n}$ and use Euclidean norms.
For a real-valued $C^2$ function $u$, let $Du$ and $D^2u$ denote its real gradient and Hessian. For $\xi\in\C^n$, define
	\[ D_\xi u(z)=\left.\frac{d}{d\epsilon}u(z+\epsilon\xi)\right|_{\epsilon=0}, \qquad \epsilon\in\mathbb R, \]
and write $D_1=D_{e_1}$. With $z_j=x_j+iy_j$, we use the Wirtinger derivatives
	\[ u_j=\frac{\partial u}{\partial z_j}=\tfrac12(u_{x_j}-iu_{y_j}), \qquad
 		u_{\bar j}=\frac{\partial u}{\partial\bar z_j}=\tfrac12(u_{x_j}+iu_{y_j}), \qquad
 		u_{j\bar k}=\frac{\partial u_j}{\partial\bar z_k}. \]
Write $\partial\bar\partial u=(u_{j\bar k})$ and set
	\[ \partial_\xi u=\sum_j u_j\xi_j,\qquad
 		\partial\bar\partial u[\xi]=\sum_{j,k}u_{j\bar k}\xi_j\overline{\xi_k}. \]
These conventions give
	\begin{equation}\label{eq:real-complex-identities}
 		2\partial_\xi u=D_\xi u-iD_{i\xi}u,\qquad
 		4\partial\bar\partial u[\xi] =D^2u[\xi,\xi]+D^2u[i\xi,i\xi].
	\end{equation}
Since $\xi$ and $i\xi$ are orthogonal real vectors of the same length,
	\[ 4|\partial_\xi u|^2=(D_\xi u)^2+(D_{i\xi}u)^2 \le |Du|^2|\xi|^2. \]
Thus $2|\partial_\xi u|\le |Du|\,|\xi|$.

\section{The three-point function}\label{SS2}

To simplify the computations, we first replace $u$ by $u/M$, so that the gradient bound in \eqref{eq:bounds} becomes $|Du|\leq 1$. 
This replaces $\lambda$ by $\lambda/M^n$, and $g$ by $g-n\log M$. 
We retain the notation $u$, $\lambda$, and $g$ for the normalised quantities. 
Since only a constant is subtracted from $g$, its modulus of continuity and Dini norm are unchanged. Thus,
	\begin{equation}\label{eq:normalised-bounds}
 		|Du|\le1,\qquad \det\left(\frac{\partial^2u}{\partial z^i\partial \bar z^j}\right)\ge\lambda,\qquad 2|\partial_\xi u|\le|\xi|.
	\end{equation}
Since $\Delta u=4\operatorname{tr}\partial\bar\partial u>0$ and $u|_{\partial\Omega}=0$, the maximum principle \cite{GT01} gives $u<0$ in $\Omega$.
By \eqref{eq:normalised-bounds}, we have
	\begin{equation}\label{eq:distance}
 		0<h:=-u(z)\le\operatorname{dist}(z,\partial\Omega).
	\end{equation}
For a fixed $z\in\Omega$, the arithmetic-geometric mean inequality gives
	\begin{align*} 
		\Delta \Big( u(\cdot) - \lambda^{1/n} |\cdot-z|^2 \Big) &= 4\operatorname{tr}\partial\bar\partial u(\cdot) - 4 \lambda^{1/n} \operatorname{tr}\partial\bar\partial |\cdot-z|^2 \\
			&\geq 4n \det\left(\frac{\partial^2u}{\partial z^i\partial \bar z^j}\right)^{1/n} - 4n \lambda^{1/n} \geq 0.
	\end{align*}
Thus the function $u(\cdot)-\lambda^{1/n}|\cdot-z|^2$ is subharmonic. 
For every $0<R<\text{dist}(z,\partial\Omega)$, by the mean-value inequality \cite{GT01} we thus get
	\[ u(z) \le \frac{1}{|\partial B_R(z)|}\int_{\partial B_R(z)}u\,d\sigma - \lambda^{1/n}R^2  \le -\lambda^{1/n}R^2. \]
Letting $R \to \text{dist}(z,\partial\Omega) $, we obtain
	\[ h \ge \lambda^{1/n} \text{dist}(z,\partial\Omega)^2. \] 
Restoring the original scaling yields the boundary estimate \eqref{bdryest} in Theorem \ref{thm:main}.

\vskip5pt
It remains to prove the Hessian estimate \eqref{eq:est}. We use the three-point maximum principle developed in \cite{HLT}. 
For the method of doubling variables in viscosity theory, see \cite{CIL92}. 
We first introduce the comparison function and explain how its nonpositivity implies \eqref{eq:est}.  

\vskip5pt
Let $z, z_+, z_-$ be three collinear points in $\overline\Omega$, with $z\in[z_-,z_+]$. 
Let $\nu\in \mathbb{S}^{2n-1}$ be a unit vector such that
	\[ z_+=z+s\nu,\qquad z_-=z-t\nu \]
for $s, t\geq0$. 
Denote $d:=s+t=|z_+ - z_-|$, and fix
	\begin{align}\label{eq-s_0-formula}
		s_0=\frac12 e^{-256I},
	\end{align}
where $I$ is the Dini norm of $g$ defined in \eqref{Dini-norm}.

We work on the admissible set $\mathcal D$ of such triples $(z,z_+,z_-)$ satisfying
	\begin{equation}\label{eq:admissible-parameters}
 		d\le s_0,\quad \text{ and }\quad 2d\le -u(z) =: h.
	\end{equation}
If $d>0$, then $z\in\Omega$, the unit direction $\nu=(z_+-z_-)/d$, and \eqref{eq:distance} gives 
	\[ d\le \frac12h \le \frac12\text{dist}(z,\partial\Omega), \] 
so the entire segment $[z_-,z_+]$ lies in $\Omega$.
We include the degenerate triples with $d=0$, for which all three points coincide, so that $\mathcal D$ is compact. 
The boundary and interior of $\mathcal D$ are taken relative to the space of all triples lying on a real affine line in $\mathbb C^n$. 
In the above coordinates, $\partial\mathcal D$ consists of the admissible triples satisfying at least one of
	\begin{equation}\label{eq:admissible-boundary}
 		s=0,\qquad t=0,\qquad d=s_0,\qquad d=\frac12h.
	\end{equation}
In particular, if $z\in\partial\Omega$, then $h=0$, and the constraint $2d\le h$ forces $s=t=0$.

\vskip5pt
For $d>0$, define the three-point comparison function by
	\begin{equation}\label{eq:comparison}
 		Z=\frac{t}{d}u(z_+)+\frac{s}{d}u(z_-)-u(z)- P,
	\end{equation}
where $P=P(s,t,h)$ is a nonnegative penalty function to be specified below, positive when $s,t>0$. 
Our aim is to choose $P$ so that $Z$ extends continuously to $\partial \mathcal D$ and satisfies $Z\le0$ on $\overline{\mathcal D}$. 
To recover the Hessian estimate, we also require
	\begin{equation}\label{reqm4p}
		P(s,t,h) \leq C e^{\left(\frac{C}{h}\right)^{n-1}} d^2
	\end{equation}
for some constant $C>0$. 

The following proposition explains how these properties imply \eqref{eq:est}. 

\begin{proposition} \label{pp2.1}
Suppose that $P$ satisfies \eqref{reqm4p}. Fix $z\in\Omega$, and assume
that $Z\le0$ on $\overline{\mathcal D}$. Then
	\begin{equation*} 
 		|D^2u(z)|\le C\exp\Big[\Big(\frac{C}{|u(z)|}\Big)^{n-1}\Big].
	\end{equation*}
\end{proposition}

\begin{proof}
Fix $z\in\Omega$, $\nu\in \mathbb{S}^{2n-1}$, and take $s=t=d/2$. 
Since $Z\le0$, by Taylor expansion, \eqref{eq:comparison}, and \eqref{reqm4p} we have 
	\begin{equation}\label{eq:hessian}
 	\begin{aligned}
 		\frac{d^2}{8}D^2u(z)[\nu,\nu]+o(d^2) &=\frac{u(z+\tfrac d2\nu)+u(z-\tfrac d2\nu)}2-u(z)\\
 					&\le C e^{\left(\frac{C}{h}\right)^{n-1}} d^2 \le C d^2 \exp\Big[\Big(\frac{C}{|u(z)|}\Big)^{n-1}\Big].
	 \end{aligned}
	\end{equation}
Dividing both sides by \(d^2/8\) and letting $d\to0$, we obtain
	\[ D^2u(z)[\nu,\nu] \leq C\exp\Big[\Big(\frac{C}{|u(z)|}\Big)^{n-1}\Big]. \]
The same upper bound holds in the unit direction $i\nu$. 
By \eqref{eq:real-complex-identities} and strict plurisubharmonicity,
	\[ 4\,\partial\bar\partial u(z)[\nu] = D^2u(z)[\nu,\nu] + D^2u(z)[i\nu,i\nu] > 0. \]
Thus the upper bound in direction $i\nu$ bounds $-D^2u(z)[\nu,\nu]$ as well. 
Taking the supremum over $\nu\in \mathbb{S}^{2n-1}$ bounds the normalised Hessian. 
\end{proof}

For the original solution, we multiply this bound by $M$ and replace $h$ by $|u(z)|/M$ in the exponential. 
Thus, once \eqref{reqm4p} and $Z\le0$ on $\mathcal D$ have been established, the Hessian estimate
\eqref{eq:est} in Theorem~\ref{thm:main} follows.

To apply the three-point maximum principle, we must exclude positive maxima of $Z$ occurring on the boundary $\partial \mathcal D$. 
This imposes further conditions on $P$. 
In fact, the penalty $P$ combines the roles of the profile $\omega$ and the localisation term in \cite[\S 3]{HLT}.
The profile is used to control the Dini oscillation of $g$, while the localisation term prevents positive maxima of $Z$ occurring on $\partial\mathcal D$.

For $d>0$, define 
	\begin{equation}\label{eq:triple-parameters} 
		\theta:= \frac{st}{d^2}.  
	\end{equation}
Since $d=s+t$ and $s,t\geq0$, we have $0\leq \theta \leq 1/4$. 
The penalty $P$ constructed below will depend on $s$ and $t$ through $d$ and $\theta$,
and may therefore be written as a function of $(d,\theta,h)$.

\begin{proposition} \label{pp2.2}
Suppose that $P$ is continuous on $\mathcal D$ with $st>0$ and satisfies
	\begin{equation}\label{bdd4P}
		P \leq C\theta d
	\end{equation}
for some constant $C>0$, and 
	\begin{equation}\label{cond4P}
		P\geq 4\theta d \quad\text{if } d=s_0;\qquad P\geq 2\theta d \quad\text{if } d=\frac12h. 
	\end{equation}
Then $Z$ extends continuously to $\mathcal D$ by setting $Z=0$ when $st=0$, and $Z\le0$ on $\partial\mathcal D$. 
Consequently, if $Z$ takes a positive value, it attains a positive maximum in the interior of the admissible domain $\mathcal D$, at a triple of distinct collinear points $(z,z_+,z_-)$. 
\end{proposition}

\begin{proof}
Applying the gradient bound $|Du|\le1$ along $[z,z_+]$ and $[z,z_-]$, we obtain
	\begin{equation}\label{eq:solution-values-bound}
	\begin{split}
 		\left|\frac td u(z_+) + \frac sd u(z_-) - u(z)\right| &\le \frac td \left| u(z_+) - u(z)\right| + \frac sd \left| u(z_-) - u(z)\right| \\
			& \le\frac td s+\frac sd t=2\theta d.
	\end{split}
	\end{equation}
By \eqref{eq:solution-values-bound} and \eqref{bdd4P}, 
	\[ |Z| \leq (2+C)\theta d. \]
Consequently, $Z$ extends continuously to $\mathcal D$ by setting $Z=0$ at the points with $st=0$, including $d=0$. 
At the remaining points of $\partial\mathcal D$, we have $s,t>0$. 
When either $d=s_0$ or $d=h/2$, by \eqref{cond4P} and \eqref{eq:solution-values-bound}, we obtain $Z\le0$ on all of $\partial\mathcal D$. 
Since $\overline{\mathcal D}$ is compact, any positive value of $Z$ therefore yields a positive maximum in its interior. 
In particular, at such a maximum, we have 
	\begin{equation}\label{eq:interior}
 		s,t>0,\qquad d<s_0,\qquad d<\frac12h,\qquad \text{and }\ P<2\theta d.
	\end{equation}
\end{proof}

We now construct $P$ satisfying \eqref{reqm4p}, \eqref{bdd4P}, and \eqref{cond4P}.
For an admissible triple with $s,t>0$, set $\ell:=\log(s_0/d)$ and define
	\begin{equation}\label{eq:price}
 		P=4s_0\theta \exp\!\bigl[K(s_0)-K(r)-\varphi(\ell,h)\bigr],
	\end{equation}
where 
	\begin{equation}\label{eq:profile-variables}
 		r := s_0(4\theta)^{1/4} e^{-\varphi(\ell,h)/2}. 
	\end{equation}
Here $K=K(r)$ is a function of one variable and controls the Dini oscillation of $g$, while $\varphi=\varphi(\ell,h)$ provides localisation. 
These functions will be specified below.

\begin{remark} \label{rmk2.1}
For the real Monge-Amp\`ere equation, the argument in \cite[\S 3]{HLT} confines the admissible triples to a compact sub-level set at an interior point $x_0$.
Convexity and quantitative control of sections provide the localisation used there to exclude positive maxima on $\partial\mathcal D$.
In the complex setting, strict plurisubharmonicity alone does not provide the convexity and section geometry used in the real argument. We therefore need a more delicate design of the penalty $P$,
allowing the middle point $z$ to range over $\Omega$ and handling the additional boundary portion $d=h/2$.
The reason for this choice of $P$ will become clear in the estimates below.
\end{remark}

For each $0<r\le s_0$, define
	\begin{equation}\label{eq:K-definition}
 		K(r) = 64 \int_0^{2r} \Big( \frac1\tau - \frac1{2r} \Big) \delta(\tau)\,d\tau, \qquad\text{ and }\quad 	K(0) = 0. 
	\end{equation}
	
\begin{proposition}
The function $K$ is nonnegative and	nondecreasing, and satisfies 
	\begin{equation}\label{eq:dini-bounds}
 		0\le K\le64I, \qquad 32\delta(r)\le rK'(r)\le\tfrac14, \qquad 0\le r(rK'(r))'\le\tfrac14 .
	\end{equation}
\end{proposition}
We remark that the lower bound for $rK'(r)$ controls the oscillation of $g$,
while the two upper bounds control the first and second derivatives of $P$.

\begin{proof}
By \eqref{eq:K-definition}, we have 
	\[ 0\le K(r) \le 64 \int_0^{2r} \frac{\delta(\tau)}{\tau}\,d\tau. \] 
The bound $K\le64I$ and continuity at $r=0$ follow from the Dini condition \eqref{Dini-norm}. 

Since the integrand in \eqref{eq:K-definition} vanishes at $\tau=2r$, differentiation gives
	\begin{equation}\label{ddK1} 
		rK'(r) = \frac{32}{r}\int_0^{2r}\delta(\tau)\,d\tau, \qquad\text{ and }\quad  r(rK'(r))' = 64\delta(2r)-rK'(r). 
	\end{equation}
These identities show that $K$ is $C^2$ for $r>0$. 
The first expression is $64$ times the average of $\delta$ over $[0,2r]$. Since $\delta$ is
nonnegative and nondecreasing,
	\begin{equation}\label{ddK2} 
		0\leq rK'(r) \leq 64\delta(2r). 
	\end{equation}
In particular, $K$ is nondecreasing and $r(rK'(r))' \geq 0$.
Restricting the integral in \eqref{ddK1} to $[r,2r]$ gives
	\[ rK'(r) \ge \frac{32}{r} r\delta(r) = 32\delta(r). \]

To obtain the upper bounds, first suppose that $I>0$. 
By the choice of $s_0$ in \eqref{eq-s_0-formula},
	\[ I \ge \int_{2s_0}^1\delta(\tau)\,\frac{d\tau}{\tau}  \ge \delta(2s_0) \log\frac1{2s_0} = 256\, I\,\delta(2s_0). \]
Consequently, since $r\leq s_0$, it follows that 
	\begin{equation}\label{ddK3} 
		64\delta(2r) \le 64\delta(2s_0) \le \frac14. 
	\end{equation}
If $I=0$, then $\delta=0$ and $K=0$, so the bounds are immediate.
Combining \eqref{ddK1}--\eqref{ddK3} proves the two upper bounds in \eqref{eq:dini-bounds}.
\end{proof}

The construction of $\varphi$ requires more care, for the reasons discussed in Remark~\ref{rmk2.1}. 
We state its required properties here and defer the construction and proofs to Section~\ref{SS4}.
 
\begin{lemma} \label{lem:phi}
For every $\Lambda\ge1$, there exist two functions $N=N(v,h)$ and $\varphi=\varphi(\ell,h)$, each continuous on $[0,\infty)\times(0,\infty)$ and $C^2$ on $(0,\infty)^2$, such that
	\begin{equation}\label{eq:span}
 		\varphi+N(\varphi,h)=2\ell \qquad\text{ for } \ell\geq0,\ h>0,
	\end{equation}
and
	\begin{equation}\label{eq:range}
 		\ell\le\varphi\le2\ell,\qquad  0\le2\ell-\varphi \le1+\frac1n\Big(\frac{\Lambda}{h}\Big)^{n-1}.
	\end{equation}
In particular, $\varphi(0,h)=N(0,h)=0$.
For $\ell,h>0$, with the derivatives of $N$ evaluated at $(\varphi(\ell,h),h)$, we have
	\begin{equation}\label{eq:distance-derivatives}
 		0<N_v\le1,\qquad N_h\le0,\qquad N_{hh}\ge0,\qquad 1\le\varphi_\ell,\qquad 2-\varphi_\ell\ge N_v,\qquad \varphi_{\ell\ell}\ge0.
	\end{equation}
The derivatives with respect to $h$ satisfy
	\begin{equation}\label{eq:phi-height-formulas}
		 0\le\varphi_h=\frac{-N_h}{1+N_v}\le|N_h|, \qquad \varphi_{hh}\ge-N_{hh}.
	\end{equation}
Here $N_h$ is taken at fixed $v$, and $\varphi_h$ at fixed $\ell$.
\end{lemma}

Choosing $\Lambda$ appropriately also gives the following estimates.
\begin{lemma} \label{lem:Lambda}
The functions $N$ and $\varphi$ in Lemma~\ref{lem:phi} can be chosen
with $\Lambda=\Lambda(n,\lambda,I)\ge1$ so that, for every $(z,z_+,z_-)\in\mathcal D$ with $s,t>0$,
	\begin{equation}\label{eq:boundary-profile}
 		\varphi-\ell \le \log2  \qquad \text{when } d=h/2,
	\end{equation}
and, if in addition $d<s_0$,
	\begin{equation}\label{eq:height-bounds}
 		2d|N_h|+d^2(\varphi_h^2+N_{hh})+\frac{2^n N_{hh}(P/\theta)^n}{\lambda d^{2(n-1)}} \le\frac{N_v}{32n}.
	\end{equation}
All three terms on the left are nonnegative, since $N_{hh}\ge0$.
The derivatives of $N$ are evaluated at $(\varphi,h)$.
\end{lemma}

With these choices of $K$ and $\varphi$, we now verify \eqref{reqm4p}, \eqref{bdd4P}, and \eqref{cond4P} for the penalty $P$ defined in \eqref{eq:price}.

\medskip
\noindent\emph{Upper bounds: \eqref{reqm4p} and \eqref{bdd4P}.}
For $s,t>0$, we have $0<4\theta\le1$. Combining $\ell\le\varphi\le2\ell$ with \eqref{eq:profile-variables} gives
	\begin{equation}\label{eq:radius-bounds}
		 (4\theta)^{1/4}d\le r\le s_0 .
	\end{equation}
Since $K$ is nonnegative and nondecreasing, \eqref{eq:price} yields
	\begin{equation}\label{eq:penalty-size}
 		4s_0\theta e^{-\varphi} \le P\le 4s_0\theta e^{K(s_0)-\varphi} \le 4e^{K(s_0)}\theta d,
	\end{equation}
where the last inequality follows from $\varphi\ge\ell=\log(s_0/d)$.
Thus \eqref{bdd4P} holds with $C=4e^{K(s_0)}$.

Substituting $4\theta\le1$ into the second last inequality of \eqref{eq:penalty-size}, we also obtain
	\begin{align*}
		P &\leq s_0 e^{K(s_0)} e^{-\varphi}.
	\end{align*}
 Since $e^{-2\ell}=(d/s_0)^2$, by the upper bound in \eqref{eq:range}, we have
 	\[ e^{-\varphi} =\left(\frac{d}{s_0}\right)^2 e^{2\ell-\varphi} \leq \left(\frac{d}{s_0}\right)^2 e^{1+\frac1n\Big(\frac{\Lambda}{h}\Big)^{n-1}}. \]
Hence, we obtain the required condition \eqref{reqm4p},
	\[ P\leq s_0^{-1}e^{1+K(s_0)} e^{\left(\frac{n^{1/(n-1)}\Lambda}{h}\right)^{n-1}}d^2 \leq C e^{\left(\frac{C}{h}\right)^{n-1}} d^2, \]
by choosing $C=\max\{s_0^{-1}e^{1+K(s_0)}, n^{1/(n-1)}\Lambda\}$.

\medskip
\noindent\emph{Boundary lower bounds: \eqref{cond4P}.}
If $d=s_0$, then $\ell=\log(s_0/d)=0$. By Lemma \ref{lem:phi}, $\varphi=\varphi(0,h)=0$. 
Therefore, by \eqref{eq:price} and $r\leq s_0$, we obtain
	\[ P =4\theta s_0\, e^{[K(s_0)-K(r)]} \geq 4\theta d.\]
If $d=h/2$, by \eqref{eq:boundary-profile} we have
	\[ e^{-\varphi} = e^{-\ell} e^{-(\varphi-\ell)} \geq \frac12 e^{-\ell} = \frac{d}{2s_0}. \]
Hence, by \eqref{eq:price} and $r\leq s_0$, we obtain
	\[  P \geq 4\theta s_0\, \frac{d}{2s_0} =2\theta d. \]
Thus both inequalities in \eqref{cond4P} hold.

\section{Estimates by variations}\label{SS3}

Fix an interior maximising triple $(z,z_+,z_-)\in\mathcal D$ with $Z>0$, and interchange the endpoints if necessary so that $t\le s$.
After a unitary change of coordinates, we may assume that
	\[ \nu=e_1,\qquad z_+=z+se_1,\qquad z_-=z-te_1. \]
Since $t\le s$ and $d=s+t$, from \eqref{eq:triple-parameters}  we have
	\begin{equation}\label{eq:ratio-bounds}
		 \frac sd\ge\frac12,\qquad  \theta\le\frac td\le2\theta,\qquad  0<\theta\le\frac14.
	\end{equation}

We first estimate the oscillation of $g$ at the three points.
By \eqref{eq:radius-bounds}, we have \(r\ge(4\theta)^{1/4}d\).
Since $4\theta\le1$, we obtain $t/d\le 4\theta\le (4\theta)^{1/4}$. 
Hence
	\[ \frac{st}{d}\le t\le r. \]
Divide $[z,z_+]$ into $\lceil s/r\rceil$, the smallest integer greater than or equal to $s/r$, equal segments. 
Applying the Dini bound on each of these segments and on $[z_-,z]$, whose length is $t\le r$, gives
	\begin{equation}\label{eq:density-modulus-bound}
	\begin{split}
 		g(z)-\frac td g(z_+)-\frac sd g(z_-) &\leq \frac td|g(z_+)-g(z)|+\frac sd|g(z_-)-g(z)| \\
				&\le\Big[\frac td(1+s/r)+\frac sd\Big]\delta(r) =\Big(1+\frac{st}{dr}\Big)\delta(r)\le2\delta(r).
	\end{split}
	\end{equation}

On the other hand, we will use variations to prove
	\begin{equation}\label{eq:contact}
		 g(z)-\frac td g(z_+)-\frac sd g(z_-)>\frac{rK'(r)}{16}.
	\end{equation}
This strict lower bound will contradict \eqref{eq:density-modulus-bound}, since $rK'(r)/16\ge2\delta(r)$ by \eqref{eq:dini-bounds}.


For a variation with complex parameter $\zeta$, we take $\zeta$ in a small disk about zero. 
At the maximising triple, we have 
	\begin{equation}\label{deritest} 
		Z_\zeta=0 \qquad \text{ and }\quad Z_{\zeta\bar\zeta}=\tfrac14\Delta_\zeta Z\le0. 
	\end{equation}
For a complex affine path \(w(\zeta)=w+\zeta\xi\), our derivative conventions give
	\[ (u\circ w)_\zeta=\partial_\xi u(w),\qquad (u\circ w)_{\zeta\bar\zeta}=\partial\bar\partial u(w)[\xi]. \]

\subsection*{First derivatives of $P$}
By construction \eqref{eq:price} and \eqref{eq:profile-variables}, the penalty $P=P(\theta,d,h)$ depends on $d$ and $h$ only through the profile $\varphi=\varphi(\ell,h)$. 
We therefore write $P=P(\theta,\varphi)$ and use subscripts to denote partial derivatives with respect to the independent variables $\theta$ and $\varphi$. 

For $\theta>0$, taking logarithms of \eqref{eq:profile-variables} gives
	\[ \log r = \log s_0 + \frac14\log(4\theta) - \frac{\varphi}{2}. \]	
Differentiating with respect to $\varphi$, with $\theta$ fixed, yields
	\[ \frac{r_\varphi}{r} = -\frac12,\qquad \text{ hence }\quad r_\varphi=-\frac{r}{2}. \]	
Similarly, differentiating with respect to $\theta$, with $\varphi$ fixed, yields
	\[ \frac{r_\theta}{r} = \frac{1}{4\theta}, \qquad\text{ hence }\quad r_\theta=\frac{r}{4\theta}. \]	
	
From \eqref{eq:price} we have 
	\[ \log P = \log(4s_0) + \log\theta + K(s_0) - K(r) - \varphi. \]
Differentiating with respect to $\varphi$, with $\theta$ fixed, and since $r_\varphi=-{r}/{2}$, we obtain
	\begin{equation*} 
		 \frac{P_\varphi}{P} = \frac{\partial}{\partial\varphi}\log P = - K'(r)r_\varphi - 1 = -1+\frac{rK'}2,
	\end{equation*}
where primes on $K$ denote ordinary derivatives. Thus,
	\begin{equation}\label{pf00}
		P-P_\varphi=P-\left(-1+\frac{rK'}2\right)P = \left(2-\frac{rK'}2\right)P.
	\end{equation}
Differentiating $\log P$ with respect to $\theta$, with $\varphi$ fixed, and since $r_\theta={r}/{(4\theta)}$, we obtain
	\[ \frac{P_\theta}{P} = \frac{1}{\theta} - K'(r)r_\theta = \frac{1}{\theta} - \frac{rK'(r)}{4\theta}. \]
Thus
	\begin{equation}\label{pf11} 
		2\theta P_\theta = \left(2-\frac{rK'(r)}{2}\right)P. 
	\end{equation}
Comparing \eqref{pf00} and \eqref{pf11} we then get
	\begin{equation}\label{eq:penalty-first}
 		 2\theta P_\theta=P-P_\varphi.
	\end{equation} 

Now, we consider a variation by moving $z_+, z_-$ along $e_1$, with $z$ fixed. 
To be specific, for a real parameter $\epsilon$ near zero, take
	\[ z(\epsilon)=z,\qquad z_+(\epsilon)=z_++\frac sd\,\epsilon e_1,\qquad  z_-(\epsilon)=z_--\frac td\,\epsilon e_1.\]
Then $d(\epsilon)=|z_+(\epsilon)-z_-(\epsilon)| = d+\epsilon$, while \(h\) and the ratios \(s(\epsilon)/d(\epsilon)\), \(t(\epsilon)/d(\epsilon)\) remain constant. Thus \(\theta\) is constant and
	\[ \left.\frac{d\ell}{d\epsilon}\right|_{\epsilon=0}=-\frac1d,\qquad  \left.\frac{dP}{d\epsilon}\right|_{\epsilon=0} =-\frac{P_\varphi\varphi_\ell}{d}. \]
Therefore, differentiating \(Z\) along this path, at $\epsilon=0$ we obtain
	\begin{equation}\label{eq:first-variation}
 		\theta\bigl(D_1u(z_+)-D_1u(z_-)\bigr) =-\frac{P_\varphi\varphi_\ell}{d}.
	\end{equation}

\subsection*{Second derivatives of $P$}
Along a variation with parameter $\zeta\in\C$, the chain rule gives
	\begin{equation}\label{eq:penalty-chain-first}
 		P_\zeta=P_\theta\theta_\zeta+P_\varphi\varphi_\zeta,\qquad \varphi_\zeta=\varphi_\ell\ell_\zeta+\varphi_h\,h_\zeta.
	\end{equation}	
Since \(\theta\) and \(\varphi\) are real-valued, differentiating \eqref{eq:penalty-chain-first} gives
	\begin{equation}\label{eq:penalty-chain-second}
 		P_{\zeta\bar\zeta}=P_\theta\theta_{\zeta\bar\zeta}+P_\varphi\varphi_{\zeta\bar\zeta}+P_{\theta\theta}|\theta_\zeta|^2+2P_{\theta\varphi}			\operatorname{Re}(\theta_\zeta\varphi_{\bar\zeta})+P_{\varphi\varphi}|\varphi_\zeta|^2.
	\end{equation}

Differentiating \eqref{eq:penalty-first} with respect to $\varphi$ gives
	\begin{equation}\label{eq:homogeneity}
 		2\theta P_{\theta\varphi}=P_\varphi-P_{\varphi\varphi}.
	\end{equation} 
By \eqref{pf00} and \eqref{pf11}, we then have
	\[ \frac{P_{\varphi\varphi}}P= \Big(1-\frac{rK'}2\Big)^2-\frac r4(rK')'. \]
By \eqref{eq:dini-bounds}, the right side is at least $(7/8)^2-1/16>0$ and at most $1-rK'/2$. From \eqref{pf00},
	\begin{equation}\label{eq:penalty-derivatives}
 		0\le P_{\varphi\varphi}\le-P_\varphi\le P.
	\end{equation} 

Differentiating \eqref{eq:penalty-first} with respect to $\theta$, multiplying by $2\theta$, and substituting the formulas for $2\theta P_\theta$ and $2\theta P_{\theta\varphi}$ gives
	\begin{equation}\label{eq:penalty-theta-theta}
 		4\theta^2P_{\theta\theta}=P_{\varphi\varphi}-P.
	\end{equation}
	
In particular, \eqref{eq:penalty-derivatives} and \eqref{eq:homogeneity} give
	\begin{equation}\label{eq:penalty-theta-phi}
		 |P_{\theta\varphi}|\le\frac{P}{\theta}.
	\end{equation}
	
\subsection*{Varying the endpoints}
We first prove
	\begin{equation}\label{eq:endpoints}
		 \frac sd\,\partial\bar\partial u(z_+)+\frac td\,\partial\bar\partial u(z_-) \le\frac{P}{\theta d^2}\operatorname{Id}.
	\end{equation}

\begin{proof}	
Fix $\xi\in\mathbb C^n$. For $\zeta\in\mathbb C$ sufficiently close to zero, consider the variations
	\[ z(\zeta)=z,\qquad z_+(\zeta)=z_++\frac sd\,\zeta\xi,\qquad  z_-(\zeta)=z_--\frac td\,\zeta\xi. \]
Clearly, the three points are collinear. 
The distance between the endpoints is 
	\[ d(\zeta)= |z_+(\zeta) - z_-(\zeta)| = |de_1+\zeta\xi|, \] 
and the ratios $s(\zeta)/d(\zeta)$, $t(\zeta)/d(\zeta)$ remain constant. 
Expanding the squared length gives
	\[ d(\zeta)^2=d^2+2d\operatorname{Re}(\zeta\xi_1)+|\zeta|^2|\xi|^2. \]
Since $\ell(\zeta)=\log(s_0/d(\zeta))=\log s_0-\tfrac12\log d(\zeta)^2$, we obtain that at $\zeta=0$, 
	\[ \ell_\zeta=-\frac{\xi_1}{2d},\qquad \ell_{\zeta\bar\zeta}=-\frac{|\xi|^2-|\xi_1|^2}{2d^2}. \]

By \eqref{eq:comparison}, 
	\[ Z(\zeta) = \frac{t}{d}u(z_+(\zeta))+\frac{s}{d}u(z_-(\zeta))-u(z)- P(\theta,d(\zeta),h). \]
The mixed derivative of the first two terms in $Z$ at $\zeta=0$ is
	\[ \frac td\Big(\frac sd\Big)^2\partial\bar\partial u(z_+)[\xi]  +\frac sd\Big(\frac td\Big)^2\partial\bar\partial u(z_-)[\xi]
 		=\theta\Big(\frac sd\,\partial\bar\partial u(z_+)[\xi] +\frac td\,\partial\bar\partial u(z_-)[\xi]\Big). \]
Since $\theta$ and $h$ are constant, \eqref{eq:penalty-chain-second} gives
	\[ P_{\zeta\bar\zeta} =  \frac{P_{\varphi\varphi}\varphi_\ell^2+ P_\varphi\varphi_{\ell\ell}}{4d^2}|\xi_1|^2
			 -\frac{P_\varphi\varphi_\ell}{2d^2}(|\xi|^2-|\xi_1|^2) \le\frac P{d^2}|\xi|^2. \]
For the last inequality, \(P_\varphi\le0\) and \(\varphi_{\ell\ell}\ge0\) give \(P_\varphi\varphi_{\ell\ell}\le0\). Moreover, \eqref{eq:penalty-derivatives} and the bound \(\varphi_\ell\le2\) in \eqref{eq:distance-derivatives} give \(P_{\varphi\varphi}\varphi_\ell^2\le4P\) and \(-P_\varphi\varphi_\ell\le2P\). 

By the inequality in \eqref{deritest}, we have
	\[ \theta\Big(\frac sd\,\partial\bar\partial u(z_+)[\xi] +\frac td\,\partial\bar\partial u(z_-)[\xi]\Big) \leq \frac P{d^2}|\xi|^2. \]
Dividing by $\theta$, we obtain the endpoint estimate \eqref{eq:endpoints}.
\end{proof}

\subsection*{Moving the middle point}
We prove that, for every $\xi\in\C^n$, there exist $\beta,\gamma\in\C$ such that
	\begin{equation}\label{eq:translation}
 		\frac td\Big(1-\frac{N_v}{32n}\Big)\partial\bar\partial u(z_+)[\xi+\beta e_1]
 		+\frac sd\,\partial\bar\partial u(z_-)[\xi+\gamma e_1]
 		\le\Big(1+\frac{\theta N_v}{32n}\Big)\partial\bar\partial u(z)[\xi],
	\end{equation}
where $N=N(v,h)$ is the function in Lemma \ref{lem:phi}. 

\begin{proof}
Fix $\xi\in\C^n$ and take $z(\zeta)=z+\zeta\xi$. We choose the endpoint paths so that $s(\zeta)/d(\zeta)$ and $t(\zeta)/d(\zeta)$ remain constant and
	\begin{equation}\label{eq:middle-path-conditions}
		 \varphi_\zeta(0)=0.
	\end{equation}
The required change in $d$ follows by differentiating \eqref{eq:span}. Since $h(\zeta)=-u(z+\zeta\xi)$, we need
	\[ 2\ell_\zeta=(1+N_v)\varphi_\zeta+N_h\,h_\zeta =-N_h\partial_\xi u(z). \]
With $N_h$ and $\partial_\xi u(z)$ evaluated at the original triple, the corresponding variations are
	\[ \begin{aligned}
		 z(\zeta)&=z+\zeta\xi,\\
		 z_+(\zeta)&=z+\zeta\xi+s\bigl(1+\zeta N_h\partial_\xi u(z)\bigr)e_1,\\
		 z_-(\zeta)&=z+\zeta\xi-t\bigl(1+\zeta N_h\partial_\xi u(z)\bigr)e_1 .
	 \end{aligned} \]
Clearly, the three points are collinear. 

The distances from $z(\zeta)$ to the two endpoints are both multiplied by $|1+\zeta N_h\partial_\xi u(z)|$, so the two ratios remain constant. 
The distance between the endpoints and the corresponding value of $\ell$ are
	\[ d(\zeta)=d\,|1+\zeta N_h\partial_\xi u(z)|,\qquad \ell(\zeta)=\ell-\log\bigl|1+\zeta N_h\partial_\xi u(z)\bigr|. \]
Differentiation at zero gives $2\ell_\zeta=-N_h\partial_\xi u(z)=N_h h_\zeta$ and $\ell_{\zeta\bar\zeta}=0$, since \(\log|1+\zeta N_h\partial_\xi u(z)|\) is harmonic near $\zeta=0$. 
Hence $(1+N_v)\varphi_\zeta(0)=0$, so $\varphi_\zeta(0)=0$ is satisfied as required. 

Since $\varphi$ is real, $\varphi_{\bar\zeta}(0)=0$ as well. 
The path derivatives at the endpoints and the height derivatives at the middle point are
	\begin{equation}\label{eq:middle-path-derivatives}
	 \begin{aligned}
		 z_+'(0)&=\xi+sN_h\partial_\xi u(z)e_1,&
		 z_-'(0)&=\xi-tN_h\partial_\xi u(z)e_1,\\
 		h_\zeta&=-\partial_\xi u(z),&
		 h_{\zeta\bar\zeta}&=-\partial\bar\partial u(z)[\xi].
	 \end{aligned}
	\end{equation}
Since $\theta$ is constant and $\varphi_\zeta=0$, from \eqref{eq:penalty-chain-second} we have
	\[  P_{\zeta\bar\zeta}=P_\varphi\varphi_{\zeta\bar\zeta}. \]
Taking a mixed derivative of \eqref{eq:span} at zero gives
	\[ 0=2\ell_{\zeta\bar\zeta}=(1+N_v)\varphi_{\zeta\bar\zeta}+N_h\,h_{\zeta\bar\zeta}+N_{hh}|h_\zeta|^2. \]
Substituting the derivatives of $h$ in \eqref{eq:middle-path-derivatives} and using $\varphi_h=-N_h/(1+N_v)$ from \eqref{eq:phi-height-formulas}, we obtain
	\[ \varphi_{\zeta\bar\zeta}=-\varphi_h\,\partial\bar\partial u(z)[\xi]-\frac{N_{hh}}{1+N_v}|\partial_\xi u(z)|^2. \]
The formula for $\varphi_h$ and the first term in \eqref{eq:height-bounds} give
	\[ 0\le\varphi_h\le|N_h|\le\frac{N_v}{64nd}. \]
Also, \eqref{eq:penalty-derivatives} and \eqref{eq:interior} give $0\le-P_\varphi\le P<2\theta d$. 
Consequently,
	\begin{equation}\label{eq:penalty-height-error}
 		0\le-P_\varphi\varphi_h \le P\varphi_h \le2\theta d\,\frac{N_v}{64nd} =\frac{\theta N_v}{32n}.
	\end{equation}
Using these bounds together with $1+N_v\ge1$ and $2|\partial_\xi u|\le|\xi|$ in \eqref{eq:normalised-bounds}, we obtain
	\begin{equation}\label{eq:middle-penalty-bound}
 	\begin{aligned}
 		P_{\zeta\bar\zeta} ={}&(-P_\varphi)\varphi_h\,\partial\bar\partial u(z)[\xi] +\frac{(-P_\varphi)N_{hh}}{1+N_v}|\partial_\xi u(z)|^2\\
					 \le{}&\frac{\theta N_v}{32n}\,\partial\bar\partial u(z)[\xi] +P N_{hh}|\partial_\xi u(z)|^2\\
 					\le{}&\frac{\theta N_v}{32n}\,\partial\bar\partial u(z)[\xi] +\tfrac14 P N_{hh}|\xi|^2.
	 \end{aligned}
	\end{equation}
Combining this estimate with $Z_{\zeta\bar\zeta}\le0$ gives
	\begin{align}\label{eq-middle-pt-var--1step}
		\frac td\,\partial\bar\partial u(z_+)[z_+'(0)]+\frac sd\,\partial\bar\partial u(z_-)[z_-'(0)]
		 \le\Big(1+\frac{\theta N_v}{32n}\Big)\partial\bar\partial u(z)[\xi] +\tfrac14 P N_{hh}|\xi|^2.
	\end{align}

To prove \eqref{eq:translation}, we shall absorb the last term into the left-hand side. 
Combining \eqref{eq:endpoints} with $s/d\ge1/2$, one can see that every eigenvalue of $\partial\bar\partial u(z_+)$ is at most $2P/(\theta d^2)$. 
Their product is at least $\lambda$ by \eqref{eq:normalised-bounds}, 
so the smallest is at least $\lambda(\theta d^2/(2P))^{n-1}$. 

By the formula for $z_+'(0)$ in \eqref{eq:middle-path-derivatives}, $|\partial_\xi u|\leq|\xi|/2$, and $d|N_h|\le N_v/(64n)\le1$ due to \eqref{eq:height-bounds} and \eqref{eq:distance-derivatives}, we obtain
	$$|z_+'(0)-\xi|\le d|N_h|\,|\xi|/2\le|\xi|/2.$$
In particular, $|z_+'(0)|^2\ge\frac14|\xi|^2.$
Combining this inequality with the last term in \eqref{eq:height-bounds} and $\theta\le t/d$, we obtain
	\[ \tfrac14 P N_{hh}|\xi|^2 \le\frac{tN_v}{128nd}\lambda\Big(\frac{\theta d^2}{2P}\Big)^{n-1}|\xi|^2 \le \frac{tN_v}{32nd}\,\partial\bar\partial u(z_+)[z_+'(0)]. \]
Substituting this estimate into \eqref{eq-middle-pt-var--1step} and using \eqref{eq:middle-path-derivatives}, we obtain \eqref{eq:translation} with
	\[ \beta=sN_h\partial_\xi u(z),\qquad \gamma=-tN_h\partial_\xi u(z). \]
\end{proof}

\subsection*{Derivation of the contradiction}
As noted at the beginning of this section, inequality \eqref{eq:contact} yields the desired contradiction. 
To establish this inequality, we now \emph{claim} that
	\begin{equation}\label{eq:axial-gain}
		 \Big(1+\frac{\theta N_v}{32n}\Big)u_{1\bar1}(z)\ge \Big(1+\frac{rK'}8+\frac{\theta N_v}{2}\Big)	 \Big[\frac td u_{1\bar1}(z_+)+\frac sd u_{1\bar1}(z_-)\Big].
	\end{equation}
Before proving \eqref{eq:axial-gain}, we first show how this estimate, together with \eqref{eq:translation}, implies \eqref{eq:contact}.

By the weighted arithmetic-geometric mean inequality,
	\begin{equation}\label{eq:axial-product}
		 \frac td\,u_{1\bar1}(z_+)+\frac sd\,u_{1\bar1}(z_-) \ge u_{1\bar1}(z_+)^{t/d}u_{1\bar1}(z_-)^{s/d}.
	\end{equation}
Set
	\[ A=\Big(1+\frac{\theta N_v}{32n}\Big)\partial\bar\partial u(z), \qquad B=\partial\bar\partial u(z_+), \qquad C=\partial\bar\partial u(z_-),
		 \qquad p=\frac td, \qquad \eta=\frac{N_v}{32n}. \]
The estimate \eqref{eq:translation} gives the hypothesis of the determinant inequality \eqref{eq:gram}. Hence
	\[ \frac{\det A}{A[e_1]} \ge (1-\eta)^{(n-1)p} \Big(\frac{\det B}{B[e_1]}\Big)^p \Big(\frac{\det C}{C[e_1]}\Big)^{1-p}. \]
On the other hand, \eqref{eq:axial-gain} and \eqref{eq:axial-product} give
	\[ A[e_1]\ge \Big(1+\frac{rK'}8+\frac{\theta N_v}{2}\Big) B[e_1]^pC[e_1]^{1-p}. \]
Multiplying the two inequalities and cancelling the factors \(B[e_1]^p C[e_1]^{1-p}\) gives
	\begin{equation}\label{detineq} 
		\det A\ge \Big(1+\frac{rK'}8+\frac{\theta N_v}{2}\Big) (1-\eta)^{(n-1)p} (\det B)^p(\det C)^{1-p}. 
	\end{equation}

From the complex Monge-Amp\`ere equation \eqref{CMA} and $g=\log f$, we have
	\[ \det A= \Big(1+\frac{\theta N_v}{32n}\Big)^n e^{g(z)}, \qquad
 		\det B=e^{g(z_+)}, \qquad \det C=e^{g(z_-)}. \]
Taking logarithms of \eqref{detineq}, we then get
	\begin{equation}\label{eq-reflection-estimate-to-final-estimate}
	\begin{aligned}
 		g(z)-\frac td g(z_+)-\frac sd g(z_-) \ge{}& \log\!\Bigl(1+\frac{rK'}8+\frac{\theta N_v}{2}\Bigr)\\
 						&-\Bigl[ -(n-1)\frac td\log\!\Bigl(1-\frac{N_v}{32n}\Bigr) +n\log\!\Bigl(1+\frac{\theta N_v}{32n}\Bigr) \Bigr].
	\end{aligned}
	\end{equation}

We now estimate the three logarithmic terms on the right-hand side. 
For the first term, from \eqref{eq:dini-bounds}, \eqref{eq:triple-parameters} and \eqref{eq:distance-derivatives}, we have
	$$0 \le rK'\le1/4,\quad 0 < \theta\le1/4,\quad\text{and}\quad 0<N_v\le1.$$
In particular, $0 \le \frac{rK'}8+\frac{\theta N_v}{2} \le 1/2.$
Using $\log(1+x)\ge x/2$ for $0\le x\le1/2$, we obtain
	\begin{equation}\label{lala11} 
		\log\!\Big(1+\frac{rK'}8+\frac{\theta N_v}{2}\Big) \ge \frac{rK'}{16}+\frac{\theta N_v}{4}. 
	\end{equation}
For the remaining two terms, using
	\[ -\log(1-x)\le2x\quad(0\le x\le1/2), \qquad \log(1+x)\le x\quad(x\ge0),\]
together with $t/d\le2\theta$ from \eqref{eq:ratio-bounds}, we obtain
	\begin{equation}\label{lala23}
 		(n-1)\frac td\Bigl[-\log\!\Bigl(1-\frac{N_v}{32n}\Bigr)\Bigr] +n\log\!\Bigl(1+\frac{\theta N_v}{32n}\Bigr) \le
		 (n-1)\,2\theta\,\frac{2N_v}{32n} +n\,\frac{\theta N_v}{32n}  \le\frac5{32}\theta N_v.
	\end{equation}
	
Substituting \eqref{lala11} and \eqref{lala23} into \eqref{eq-reflection-estimate-to-final-estimate} and noting that $5/32<1/4$ and $\theta N_v>0$, we obtain
	\[ g(z)-\frac td g(z_+)-\frac sd g(z_-) >\frac{rK'}{16}. \]
Thus the claimed estimate \eqref{eq:axial-gain} implies the desired inequality \eqref{eq:contact}.

\subsection*{The reflected variation}
It remains to prove \eqref{eq:axial-gain}. 
\begin{proof}
For $\zeta\in\mathbb C$ sufficiently close to zero, consider the variations
	\[ z(\zeta)=z+\zeta e_1,\qquad z_+(\zeta)=z_+-\bar\zeta e_1,\qquad z_-(\zeta)=z_--\bar\zeta e_1. \]
Subtracting the middle point from the endpoints gives
	\[ s(\zeta)=s-\zeta-\bar\zeta,\qquad t(\zeta)=t+\zeta+\bar\zeta,\qquad d(\zeta)=d. \]
Note that the $\zeta$- and $\bar\zeta$-derivatives of $t(\zeta)/d$ both equal $1/d$, 
and those of $s(\zeta)/d$ both equal $-1/d$.

Note that the endpoint moves according to the complex conjugate $\bar\zeta$ of the parameter.
So, by differentiation, at $\zeta=0$, we have
	\[ (u\circ z_\pm)_\zeta=-u_{\bar1}(z_\pm),\quad (u\circ z_\pm)_{\bar\zeta}=-u_1(z_\pm),\quad (u\circ z_\pm)_{\zeta\bar\zeta}=u_{1\bar1}(z_\pm), \]
and also $(u\circ z)_{\zeta\bar\zeta}=u_{1\bar1}(z)$.

When applying $\partial_{\bar\zeta}\partial_\zeta$ to the first two terms of $Z(\zeta)$, 
we also differentiate the factors $t(\zeta)/d$ and $s(\zeta)/d$. 
The resulting terms involving one derivative of a weight and one derivative of $u$ are
	\[ -\frac{2\operatorname{Re}u_1(z_+)}d+\frac{2\operatorname{Re}u_1(z_-)}d =-\frac{D_1u(z_+)-D_1u(z_-)}d=\frac{P_\varphi\varphi_\ell}{\theta d^2}, \]
where we used \eqref{eq:first-variation} in the last equality.
Combining the mixed derivatives with these two terms gives
	\begin{equation}\label{eq:reflection-values}
		\Big[\frac{t}{d}u(z_+)+\frac{s}{d}u(z_-)-u(z) \Big]_{\zeta\bar \zeta}= \frac td u_{1\bar1}(z_+)+\frac sd u_{1\bar1}(z_-)-u_{1\bar1}(z)
       +\frac{P_\varphi\varphi_\ell}{\theta d^2}.
	\end{equation}

For the penalty $P(\zeta)$, the product \(\theta(\zeta)=s(\zeta)t(\zeta)/d^2\) gives
	\[ \theta_\zeta=\theta_{\bar\zeta}=\frac{s-t}{d^2},\qquad \theta_{\zeta\bar\zeta}=-\frac2{d^2},\qquad |\theta_\zeta|^2=\frac{1-4\theta}{d^2}. \]
The distance $d$ between the endpoints stays fixed, so $\varphi$ varies only through $h(\zeta)=-u(z+\zeta e_1)$. 
Thus
	\[ \varphi_\zeta=\varphi_h\,h_\zeta,\qquad \varphi_{\zeta\bar\zeta} =\varphi_h\,h_{\zeta\bar\zeta}+\varphi_{hh}|h_\zeta|^2, \]
where
	\[ h_\zeta=-u_1(z),\qquad h_{\zeta\bar\zeta}=-u_{1\bar1}(z). \]
Substituting these formulas and the derivatives of $\theta$ into \eqref{eq:penalty-chain-second}, we obtain
	\begin{equation}\label{eq:reflection-penalty}
	 \begin{aligned}
		 P_{\zeta\bar\zeta} ={}&\frac{(1-4\theta)P_{\theta\theta}-2P_\theta}{d^2} -P_\varphi\varphi_h u_{1\bar1}(z)\\
 					&+2P_{\theta\varphi}\varphi_h\operatorname{Re}(\theta_\zeta h_{\bar\zeta}) +(P_{\varphi\varphi}\varphi_h^2+P_\varphi\varphi_{hh})|u_1(z)|^2.
	 \end{aligned}
	\end{equation}

At the maximum triple, $\zeta=0$, by $Z_{\zeta\bar\zeta}\leq0$ in \eqref{deritest} we have
	\begin{align}\label{eq-max-ineq-reflection}
		0\ge \frac td u_{1\bar1}(z_+)+\frac sd u_{1\bar1}(z_-)-u_{1\bar1}(z) +\frac{P_\varphi\varphi_\ell}{\theta d^2} -P_{\zeta\bar\zeta}.
	\end{align}
First, combining the first term in \eqref{eq:reflection-penalty} with the term $P_\varphi\varphi_\ell/(\theta d^2)$, we get
	\[ \frac{P_\varphi\varphi_\ell}{\theta d^2} -\frac{(1-4\theta)P_{\theta\theta}-2P_\theta}{d^2} = \frac{1}{\theta^2d^2}
		\big[ \theta P_\varphi\varphi_\ell -\theta^2\bigl((1-4\theta)P_{\theta\theta}-2P_\theta\bigr) \big]. \]
Using the formulas for $P_\theta$ and $P_{\theta\theta}$ in \eqref{eq:penalty-first} and \eqref{eq:penalty-theta-theta}, respectively, we obtain
	\begin{equation}\label{eq:reflection-lower}
	\begin{aligned}
		\theta P_\varphi\varphi_\ell -\theta^2\bigl((1-4\theta)P_{\theta\theta}-2P_\theta\bigr)
			&= \theta\bigl[P+(\varphi_\ell-1)P_\varphi\bigr] +\frac14(1-4\theta)(P-P_{\varphi\varphi})\\
			&\ge \theta\bigl[P+(\varphi_\ell-1)P_\varphi\bigr] +\frac14(1-4\theta)(P+P_\varphi)\\
			&= \frac14(P+P_\varphi) +\theta(2-\varphi_\ell)(-P_\varphi),
	\end{aligned}
	\end{equation}
where we used $P_{\varphi\varphi}\le-P_\varphi$ by \eqref{eq:penalty-derivatives} and $1-4\theta \ge 0$.
From the formula for $P_\varphi/P$, or changing sign in \eqref{pf00}, we have
	\[ P+P_\varphi=\frac12PrK'(r), \]
while $rK'(r)\le1/4$ in \eqref{eq:dini-bounds} implies
	\[ -P_\varphi = P\Big(1-\frac{rK'(r)}2\Big) \ge \frac78P. \]
Combining these bounds with $2-\varphi_\ell\ge N_v$ from \eqref{eq:distance-derivatives} gives
	\begin{equation}\label{eq:reflection-lower-final}
	\begin{aligned}
		\frac{P_\varphi\varphi_\ell}{\theta d^2} -\frac{(1-4\theta)P_{\theta\theta}-2P_\theta}{d^2}
		\ge \frac{P}{\theta^2d^2} \Big(\frac{rK'(r)}8+\frac78\theta N_v\Big).
	\end{aligned}
	\end{equation}

We next estimate the last two terms in \eqref{eq:reflection-penalty}.
By \eqref{eq:penalty-derivatives} and \eqref{eq:phi-height-formulas},
	\[ P_{\varphi\varphi}\varphi_h^2+P_\varphi\varphi_{hh} \le P(\varphi_h^2+N_{hh}), \]
so, using $|u_1(z)|\le1/2$,
	\[ \bigl(P_{\varphi\varphi}\varphi_h^2+P_\varphi\varphi_{hh}\bigr)|u_1(z)|^2 \le\frac14P(\varphi_h^2+N_{hh}). \]
For the other term, \eqref{eq:penalty-theta-phi} and
	\[ |\theta_\zeta|=\frac{|s-t|}{d^2}\le\frac1d, \qquad |h_\zeta|=|u_1(z)|\le\frac12 \]
imply the estimate
	\[ \left| 2P_{\theta\varphi}\varphi_h \operatorname{Re}(\theta_\zeta h_{\bar\zeta}) \right|
		\le 2\frac{P}{\theta}\varphi_h\frac1d\frac12 =\frac{P}{\theta d}\varphi_h. \]
Consequently,
	\begin{equation}\label{eq:reflection-error}
	\begin{aligned}
		2P_{\theta\varphi}\varphi_h \operatorname{Re}(\theta_\zeta h_{\bar\zeta}) +(P_{\varphi\varphi}\varphi_h^2+P_\varphi\varphi_{hh})|u_1(z)|^2
		&\le \frac{P}{\theta^2d^2} \Big[ \theta d\varphi_h +\frac14\theta^2d^2(\varphi_h^2+N_{hh}) \Big] \\
		&\le \frac{P}{\theta^2d^2}\frac{\theta N_v}{32n},
	\end{aligned}
	\end{equation}
where the last inequality follows from the first two terms on the left-hand side of \eqref{eq:height-bounds}.

Substituting \eqref{eq:reflection-error} and \eqref{eq:reflection-lower-final} into \eqref{eq-max-ineq-reflection} gives
	\[ (1-P_\varphi\varphi_h)u_{1\bar1}(z) -\frac td u_{1\bar1}(z_+) -\frac sd u_{1\bar1}(z_-)
		\ge \frac{P}{\theta^2d^2} \Big[ \frac{rK'(r)}8 +\Big(\frac78-\frac1{32n}\Big)\theta N_v \Big]. \]
By \eqref{eq:penalty-height-error}, we have
	\begin{equation}\label{eq:reflection-middle-coefficient}
		1 \le 1-P_\varphi\varphi_h \le1+\frac{\theta N_v}{32n}.
	\end{equation}
Since $u_{1\bar1}(z)>0$, we then obtain
	\begin{equation}\label{eq:axial} 
		\Big(1+\frac{\theta N_v}{32n}\Big)u_{1\bar1}(z) -\frac td u_{1\bar1}(z_+) -\frac sd u_{1\bar1}(z_-)
		\ge \frac{P}{\theta^2d^2} \Big( \frac{rK'(r)}8+\frac12\theta N_v \Big),
	\end{equation}
where we used $7/8-1/(32n)\ge1/2$.

Finally, since $t\le s$ and $u_{1\bar1}(z_\pm)>0$, applying \eqref{eq:endpoints} in the direction $e_1$ gives
	\[\begin{aligned}
		\frac td u_{1\bar1}(z_+)+\frac sd u_{1\bar1}(z_-) &\le \frac st \Big[\frac sd u_{1\bar1}(z_+)+\frac td u_{1\bar1}(z_-)\Big]\\
					&\le \frac st\,\frac{P}{\theta d^2}  =\Big(\frac sd\Big)^2\frac{P}{\theta^2d^2} \le\frac{P}{\theta^2d^2}.
	\end{aligned} \]
Since $rK'(r)/8+\theta N_v/2\ge0$, we may use the preceding estimate as a lower bound for $P/(\theta^2d^2)$ on the right of \eqref{eq:axial}. Adding the sum to both sides gives
	$$\Big(1+\frac{\theta N_v}{32n}\Big)u_{1\bar1}(z)\ge  \Big(1+\frac{rK'}8+\frac{\theta N_v}{2}\Big) \Big[\frac td u_{1\bar1}(z_+)+\frac sd u_{1\bar1}(z_-)\Big].$$
This proves \eqref{eq:axial-gain} as claimed. 
\end{proof}

\subsection*{Proof of Theorem \ref{thm:main}}

Since $rK'(r)/16\ge2\delta(r)$ by \eqref{eq:dini-bounds}, the strict lower bound \eqref{eq:contact} contradicts the upper bound \eqref{eq:density-modulus-bound} arising from the Dini continuity of $g$. 
This rules out any positive interior maximum of $Z$.
It follows from Proposition~\ref{pp2.2} that $Z\le0$ on $\overline{\mathcal D}$. 
The desired Hessian estimate \eqref{eq:est} now follows from Proposition~\ref{pp2.1}, completing the proof. \qed

\section{Construction of the auxiliary functions}\label{SS4}

We now construct the functions in Lemma~\ref{lem:phi} and prove Lemma~\ref{lem:Lambda}. 
Until the final choice of $\Lambda$, the parameter $\Lambda\ge1$ is arbitrary.

\subsection*{Construction of $N$}
For $v\ge0$ and $h>0$, define
	\begin{equation}\label{eq:N}
 		N(v,h)=v-\int_0^v \Big(1-\frac1{(1+v-q)^2}\Big)\min\{1,hq^{1/(n-1)}/\Lambda\}\,dq .
	\end{equation}

\begin{lemma}\label{lem:N}
The function $N$ is $C^2$ for $v,h>0$, and
	\begin{equation}\label{eq:N-bounds}
 		0\le N\le\min\big\{v,1+(\Lambda/h)^{n-1}/n\big\},\qquad
 		0\le v-N\le (h/\Lambda)(1+v)^2 .
	\end{equation}
Its first and second derivatives satisfy
	\begin{equation}\label{eq:N-derivatives}
 	\begin{gathered}
 		(1+v)^{-2}\le N_v\le1,\qquad N_{vv}\le0,\qquad N_{vh}\le0,\\
 		0\le -N_h\le (1+v)^2/\Lambda,\qquad
 		0\le N_{hh}\le (n-1)(1+v)^3/\Lambda^2 .
	 \end{gathered}
	\end{equation}
Moreover,
	\begin{equation}\label{eq:N-hh-support}
 		N_{hh}=0\qquad\text{when }hv^{1/(n-1)}\le\Lambda.
	\end{equation}
\end{lemma}

\begin{proof}
For simplicity, write $f(q,h)=\min\{1,hq^{1/(n-1)}/\Lambda\}$. 
We first prove the first bound for $N$ in \eqref{eq:N-bounds}.
The two factors under the integral in \eqref{eq:N} are between $0$ and $1$, 
so $0\le N\le v$.
To obtain the other upper bound for $N$, write
	\[ N=\int_0^v(1-f(q,h))\,dq+\int_0^v\frac{f(q,h)}{(1+v-q)^2}\,dq.\]
For the second integral, we write
	$$\int_0^v\frac{f(q,h)}{(1+v-q)^2}\,dq \le \int_0^v\frac{1}{(1+v-q)^2}\,dq \le 1.$$
For the first integral, extending the interval to $[0,\infty)$ and substituting $q=(\Lambda/h)^{n-1}t$, we obtain
	\[ \int_0^\infty (1-f(q,h))\,dq =(\Lambda/h)^{n-1}\int_0^1(1-t^{1/(n-1)})\,dt =(\Lambda/h)^{n-1}/n. \]
Hence, $N \le 1+(\Lambda/h)^{n-1}/n$.
This proves the first bound of $N$ in \eqref{eq:N-bounds}.

For the second estimate in \eqref{eq:N-bounds}, note that $f(q,h)\le h v^{1/(n-1)}/\Lambda$ for $q\le v$.
Therefore,
	\[ v-N\le(h/\Lambda)v^{1+1/(n-1)}\le(h/\Lambda)(1+v)^2. \]

We next prove the derivative estimates in \eqref{eq:N-derivatives}.
We first consider the derivatives in $v$.
The integrand in \eqref{eq:N} vanishes at $q=v$, so differentiating with respect to $v$, with $h$ fixed, yields
	\begin{align}\label{eq-N_v}
 		N_v=1-2\int_0^v\frac{f(q,h)}{(1+v-q)^3}\,dq.
	\end{align}
Since $0\le f\le1$, we have $N_v\le1$ and
	\[ N_v\ge1-2\int_0^v\frac{dq}{(1+v-q)^3} =\frac1{(1+v)^2}. \]
For the second derivative in $v$, a direct computation yields
	\[ N_{vv}=-2f(v,h) +6\int_0^v\frac{f(q,h)}{(1+v-q)^4}\,dq. \]
By the monotonicity of $f$ in its first variable and a straightforward computation, we have
	\[ N_{vv} \le-2f(v,h)+6f(v,h)\int_0^v\frac{dq}{(1+v-q)^4} = -\frac{2f(v,h)}{(1+v)^3}\le0. \]

Next, we consider the derivatives with respect to \(h\).
For simplicity, set
	\begin{align}\label{eq-formula-a-estimate-for-N}
 		a=\Big(\frac{\Lambda}{h}\Big)^{n-1}.
	\end{align}
Then,
	\[f(q,h)= \begin{cases}
		hq^{1/(n-1)}/\Lambda &\text{if } q \le a,\\
		1 &\text{if } q \ge a.
	\end{cases} \]
If $v> a$, we write
	$$N(v,h) = v - \int_0^a \Big(1-\frac1{(1+v-q)^2}\Big) \frac{h q^{1/(n-1)}}{\Lambda} dq - \int_a^v \Big(1-\frac1{(1+v-q)^2}\Big) dq.$$
Then, it is straightforward to check that
	\begin{align*}
		N_h = -\frac{1}{\Lambda} \int_0^a \Big(1-\frac1{(1+v-q)^2}\Big) q^{1/(n-1)} dq.
	\end{align*}
If $v <a$, then
	$$N(v,h) = v - \int_0^v \Big(1-\frac1{(1+v-q)^2}\Big) \frac{h q^{1/(n-1)}}{\Lambda} dq,$$
and hence
	$$N_h = -\frac{1}{\Lambda} \int_0^v \Big(1-\frac1{(1+v-q)^2}\Big) q^{1/(n-1)} dq.$$
These imply $N_h$ exists on $(0,\infty)^2$ and is continuous, and
	\begin{align}\label{eq-N_h-formula}
 		N_h=-\frac1\Lambda\int_0^{\min\{v,a\}} \Big(1-\frac1{(1+v-q)^2}\Big)q^{1/(n-1)}\,dq.
	\end{align}
The factor in parentheses lies between $0$ and $1$. Therefore,
	\[ 0\le-N_h  \le\frac1\Lambda\int_0^v q^{1/(n-1)}\,dq =\frac{n-1}{n\Lambda}v^{1+1/(n-1)}  \le\frac{(1+v)^2}{\Lambda}, \]
where we used $n\ge2$.

We next compute the mixed derivatives.
Consider the cases $v<a$ and $v>a$ separately, as in the computation of $N_h$.
Differentiating \eqref{eq-N_v} with respect to $h$ and \eqref{eq-N_h-formula} with respect to $v$,
we can obtain that the mixed derivatives exist on $(0,\infty)^2$ and are continuous, and
	\[ N_{vh}=N_{hv} =-\frac2\Lambda\int_0^{\min\{v,a\}} \frac{q^{1/(n-1)}}{(1+v-q)^3}\,dq. \]
In particular, $N_{vh},N_{hv}\le0$.

Finally, we compute $N_{hh}$. 
If $v<a$, the integral in \eqref{eq-N_h-formula} is independent of $h$, so $N_{hh}=0$.
If $v>a$, using the expression of $a$ in \eqref{eq-formula-a-estimate-for-N}, we have
	\[ N_{hh} =-\frac1\Lambda \Big(1-\frac1{(1+v-a)^2}\Big)a^{1/(n-1)}a_h =\frac{(n-1)a}{h^2} \Big(1-\frac1{(1+v-a)^2}\Big). \]
Since the factor in the parentheses vanishes at $v=a$, we conclude that $N_{hh}$ exists on $(0,\infty)^2$ and is continuous, 
$N_{hh} \ge 0$, and
	\[ N_{hh}=0 \quad\text{ when }hv^{1/(n-1)}\le\Lambda. \]
Note that $v \le a$ if and only if $hv^{1/(n-1)}\le\Lambda$.
This proves \eqref{eq:N-hh-support}.

For the upper bound of $N_{hh}$ in \eqref{eq:N-derivatives}, it suffices to consider $v>a$. 
Since $h^{-2}=a^{2/(n-1)}/\Lambda^2$, we have
	\[ \begin{aligned}
 		0\le N_{hh} \le\frac{(n-1)a}{h^2}  =\frac{n-1}{\Lambda^2}a^{1+2/(n-1)} 
		\le\frac{n-1}{\Lambda^2}v^{1+2/(n-1)} \le\frac{n-1}{\Lambda^2}(1+v)^3,
	 \end{aligned} \]
where we used $n\ge2$.
\end{proof}

\subsection*{Construction of \texorpdfstring{\(\varphi\)}{phi}}
The function $N$ is defined explicitly by \eqref{eq:N}, while $\varphi$ is determined implicitly by \eqref{eq:span}.
To be specific, we now prove Lemma~\ref{lem:phi} as follows.

\begin{proof}[Proof of Lemma~\ref{lem:phi}]
We first establish the existence of $\varphi$. Let $N$ be as in \eqref{eq:N} and satisfy Lemma~\ref{lem:N}.
Since $N\ge0$ and $N_v>0$, for fixed $h>0$, the function $v\mapsto v+N(v,h)$
is strictly increasing, vanishes at $v=0$, and is at least $v$.
Hence, for each $\ell\ge0$, the equation \eqref{eq:span} admits a unique solution $\varphi=\varphi(\ell,h)\ge0$.
The implicit function theorem implies that $\varphi$ is $C^2$ for $\ell,h>0$.

We next prove \eqref{eq:range}.
By \eqref{eq:N-bounds}, we have $0\le N\le v$.
Substituting this estimate into \eqref{eq:span}, we obtain $\ell\le\varphi\le2\ell$.
In particular, $\varphi$ is continuous at $\ell=0$.
Since $2\ell-\varphi=N$, the bound for $N$ in \eqref{eq:N-bounds} implies the second estimate in \eqref{eq:range}.

Next, we prove \eqref{eq:distance-derivatives}.
The corresponding statements for $N$ follow from \eqref{eq:N-derivatives}.
On the other hand, differentiating \eqref{eq:span} at fixed $h$ gives
	\[ \varphi_\ell=\frac2{1+N_v},\qquad \text{and }\quad \varphi_{\ell\ell} =-\frac{N_{vv}\varphi_\ell^2}{1+N_v}. \]
The estimate $N_v\le1$ and the sign $N_{vv}\le0$ in \eqref{eq:N-derivatives} imply
$\varphi_\ell\ge1$, $\varphi_{\ell\ell}\ge0$, and
	\[ 2-\varphi_\ell=\frac{2N_v}{1+N_v}\ge N_v. \]
This proves the remaining assertions of \eqref{eq:distance-derivatives}.

Finally, we prove \eqref{eq:phi-height-formulas}.
At fixed $\ell$, differentiating \eqref{eq:span} gives
	\[ \varphi_h=-\frac{N_h}{1+N_v},\qquad \text{and }\quad  \varphi_{hh} =-\frac{N_{hh}+2N_{vh}\varphi_h+N_{vv}\varphi_h^2}{1+N_v}. \]
Since $N_h\le0$ and $N_v\ge0$ by \eqref{eq:N-derivatives}, we obtain $0\le\varphi_h\le|N_h|$.
On the other hand, since $N_{vh}\le0$, $N_{vv}\le0$, and $N_{hh}\ge0$ by \eqref{eq:N-derivatives}, we conclude that $\varphi_{hh}\ge-N_{hh}$.
This finishes the proof of \eqref{eq:phi-height-formulas}.
\end{proof}

\subsection*{Choice of \texorpdfstring{\(\Lambda\)}{Lambda}}
Finally, we establish the estimates in Lemma~\ref{lem:Lambda} by choosing $\Lambda$ sufficiently large.

\begin{proof}[Proof of Lemma~\ref{lem:Lambda}]
All derivatives of $N$ in this proof are evaluated at $(\varphi(\ell,h),h)$.
Denote by $C(n,I)$ (different from line to line) a constant depending only on $n$ and $I$.

We first estimate $\varphi-\ell$ on the boundary portion $d=h/2$.
By \eqref{eq:span},
	\[ \varphi-\ell=\frac12\bigl(\varphi-N(\varphi,h)\bigr). \]
Using the second estimate in \eqref{eq:N-bounds}, with $v = \varphi$, we obtain
	\[ 0\le\varphi-\ell \le\frac{h}{2\Lambda}(1+\varphi)^2. \]
Note that $d=s_0e^{-\ell}$ by the definition of $\ell$,
and $\varphi\le2\ell$ in \eqref{eq:range}.
On $d=h/2$, we have
	\[ 0\le\varphi-\ell \le\frac{s_0}{\Lambda}e^{-\ell}(1+2\ell)^2 \le\frac{C(n,I)}{\Lambda}, \]
where we used $\sup_{\ell \ge 0}e^{-\ell}(1+2\ell)^2 < \infty$.
We point out that $s_0$, given by \eqref{eq-s_0-formula}, depends only on $I$.
Thus, for $\Lambda$ sufficiently large, depending only on $n$ and $I$, \eqref{eq:boundary-profile} holds.

We next estimate the three terms on the left-hand side of \eqref{eq:height-bounds}. 
For the first term, by the definition of $\ell$, \eqref{eq:span}, and $N\ge0$, we have
	\[ d=s_0e^{-\ell} =s_0e^{-(\varphi+N(\varphi,h))/2} \le s_0e^{-\varphi/2}. \]
This estimate for $d$ will be used repeatedly in the argument below.
The bound for $N_h$ in \eqref{eq:N-derivatives} therefore gives
	\begin{align}\label{eq-estimate-Lambda-1}
		 2d|N_h| \le\frac{2s_0}{\Lambda}e^{-\varphi/2}(1+\varphi)^2.
	\end{align}

Next, we estimate the second term on the left-hand side of \eqref{eq:height-bounds}.
By the estimate of $\varphi_h$ in \eqref{eq:phi-height-formulas}
and the estimate of $N_h$ in \eqref{eq:N-derivatives}, we have
	\[ d^2\varphi_h^2 \le d^2 |N_h|^2 \le\frac{s_0^2}{\Lambda^2}e^{-\varphi}(1+\varphi)^4. \]
In addition, by the estimate of $N_{hh}$ in \eqref{eq:N-derivatives},
	\[ d^2N_{hh} \le\frac{(n-1)s_0^2}{\Lambda^2}e^{-\varphi}(1+\varphi)^3. \]
Hence, we obtain
	\begin{align}\label{eq-estimate-Lambda-2}
		 d^2(\varphi_h^2+N_{hh}) \le\frac{ns_0^2}{\Lambda^2}e^{-\varphi}(1+\varphi)^4.
	\end{align}

Finally, we estimate the third term in \eqref{eq:height-bounds}.
If $N_{hh}=0$, there is nothing to prove. 
By \eqref{eq:N-hh-support}, we may assume $h\varphi^{1/(n-1)}>\Lambda$, equivalently,
$\left(\frac{\Lambda}{h}\right)^{n-1}<\varphi$.
By the first upper bound for $P$ in \eqref{eq:penalty-size}
and the upper bound for $K$ in \eqref{eq:dini-bounds},
we have
	\[ \frac{P}{\theta} \le4s_0e^{K(s_0)-\varphi} \le4s_0e^{64I}e^{-\varphi}. \]
In order to estimate the third term in \eqref{eq:height-bounds},
we need to obtain an upper bound of $e^{-n\varphi}/ d^{2(n-1)}$.
Writing $d=s_0e^{-(\varphi+N(\varphi,h))/2}$ as above,
we have
	\[ \frac{e^{-n\varphi}}{d^{2(n-1)}}  =s_0^{-2(n-1)}e^{-\varphi+(n-1)N(\varphi,h)} \le s_0^{-2(n-1)}e^{n-1}e^{-\varphi/n}, \]
where we used the first estimate in \eqref{eq:N-bounds} and bounded $N$ by
	\[ N(\varphi,h)  \le1+\frac1n\Big(\frac{\Lambda}{h}\Big)^{n-1}  \le1+\frac{\varphi}{n}. \]
Combining these estimates with the upper bound for $N_{hh}$ in \eqref{eq:N-derivatives}, we obtain
	\begin{align}\label{eq-estimate-Lambda-3}
		 \frac{2^nN_{hh}(P/\theta)^n}{\lambda d^{2(n-1)}} \le\frac{2^n(4s_0)^ne^{64nI}}{\lambda} \frac{N_{hh}e^{-n\varphi}}{d^{2(n-1)}}
			 \le\frac{C(n,I)}{\lambda\Lambda^2} e^{-\varphi/n}(1+\varphi)^3.
	\end{align}

Now, note that all the expressions in \eqref{eq-estimate-Lambda-1}, \eqref{eq-estimate-Lambda-2}, and \eqref{eq-estimate-Lambda-3}
contain an exponentially decaying function in $\varphi$ and a positive power of $1 + \varphi$.
Combining \eqref{eq-estimate-Lambda-1}, \eqref{eq-estimate-Lambda-2}, and \eqref{eq-estimate-Lambda-3}
with the lower bound $N_v \ge (1 + \varphi)^{-2}$, we conclude that
	\[ 2d|N_h|+d^2(\varphi_h^2+N_{hh}) +\frac{2^nN_{hh}(P/\theta)^n}{\lambda d^{2(n-1)}}
		\le C(n,I)\Big(\frac{1}{\Lambda} +\frac{1}{\Lambda^2} +\frac{1}{\lambda\Lambda^2} \Big) N_v. \]
Choosing $\Lambda=\Lambda(n,\lambda,I)$ sufficiently large so that
	\[ C(n,I)\Big(\frac{1}{\Lambda} +\frac{1}{\Lambda^2} +\frac{1}{\lambda\Lambda^2} \Big) \le\frac1{32n}, \]
we then obtain \eqref{eq:height-bounds}.
This completes the proof of Lemma \ref{lem:Lambda}.
\end{proof}

\appendix
\section{A determinant inequality}

Let $A,B,C$ be positive Hermitian forms on $\C^n$, $0<p<1$ and $0\le\eta<1$. 
Suppose that for every $\xi\in\C^n$ one can choose complex numbers $\beta,\gamma \in\C$ such that
	\[ A[\xi]\ge p(1-\eta)B[\xi+\beta e_1]+(1-p)C[\xi+\gamma e_1]. \]
Then
	\begin{equation}\label{eq:gram}
		 \frac{\det A}{A[e_1]} \ge (1-\eta)^{(n-1)p} \Big(\frac{\det B}{B[e_1]}\Big)^p \Big(\frac{\det C}{C[e_1]}\Big)^{1-p}.
	\end{equation}
	
Here, we identify each Hermitian form with its matrix in the standard basis of $\C^n$ and use the same notation for both. 
In particular, $\det A$ denotes the determinant of the matrix representing $A$.
We adopt the convention $A[\xi]=\xi^*A\xi$, where $\xi^*$ is the conjugate transpose of $\xi$.
Accordingly, the matrix representing the Levi form of $u$ under this convention is the transpose of $(u_{j\bar k})$, which has the same determinant and diagonal entries. 

\begin{proof}
Set $v_1=e_1$. For $j=2,\ldots,n$, define $v_j\in\C^n$ by
	\[ v_j=e_j-\sum_{k=1}^{j-1} \frac{v_k^*Ae_j}{v_k^*Av_k}\,v_k. \]
The coefficients are chosen so that $v_i^*Av_j=0$ whenever $i<j$.
Thus the vectors $v_1,\ldots,v_n$ are mutually orthogonal with respect to the inner product defined by $A$.

Each $v_j$ differs from $e_j$ only by a linear combination of $e_1,\ldots,e_{j-1}$. 
Hence their column matrix $V=(v_1,\ldots,v_n)$ is upper triangular with diagonal entries equal to $1$, so $\det V=1$. 
Moreover, the matrix $V^*AV=(v_i^*Av_j)_{i,j=1}^n$ is diagonal, with diagonal entries $A[v_1],\ldots,A[v_n]$. 
Therefore
	\[ \det A=\det(V^*AV) =\prod_{j=1}^n A[v_j]  =A[e_1]\prod_{j=2}^n A[v_j], \]
which gives
	\begin{equation}\label{bbMA} 
		\frac{\det A}{A[e_1]}=\prod_{j=2}^n A[v_j]. 
	\end{equation}

For each $j=2,\ldots,n$, the hypothesis provides complex numbers $\beta_j,\gamma_j\in\C$ such that
	\[ A[v_j]\ge  p(1-\eta)B[v_j+\beta_je_1]  +(1-p)C[v_j+\gamma_je_1]. \]
Applying the weighted arithmetic-geometric mean inequality $pX+(1-p)Y\ge X^pY^{1-p}$, we obtain
	\[ A[v_j]\ge (1-\eta)^p B[v_j+\beta_je_1]^p C[v_j+\gamma_je_1]^{1-p}. \]
Multiplying these inequalities for $j=2,\ldots,n$ gives
	\begin{equation}\label{ineqABC} 
		\prod_{j=2}^n A[v_j]\ge (1-\eta)^{(n-1)p} \Bigl(\prod_{j=2}^n B[v_j+\beta_je_1]\Bigr)^p \Bigl(\prod_{j=2}^n C[v_j+\gamma_je_1]\Bigr)^{1-p}. 
	\end{equation}

To estimate the product involving $B$, set
	\[ w_1=e_1,\qquad w_j=v_j+\beta_je_1\quad (j=2,\ldots,n), \qquad W=(w_1,\ldots,w_n). \]
Adding a multiple of $e_1$ to $v_j$ changes only its first coordinate.
Thus $W$ remains upper triangular with diagonal entries equal to $1$, and hence $\det W=1$.
It follows that
	\[ \det(W^*BW)=|\det W|^2\det B=\det B. \]
The matrix $W^*BW$ is positive definite, and its diagonal entries are
 	$$B[e_1],B[v_2+\beta_2e_1],\ldots,B[v_n+\beta_ne_1]. $$
By Hadamard’s inequality,
	\begin{equation}\label{bbMB} 
		\prod_{j=2}^n B[v_j+\beta_je_1]\ge\frac{\det B}{B[e_1]}. 
	\end{equation}
Repeating the same argument with $C$ and $\gamma_j$ gives
	\begin{equation}\label{bbMC} 
		\prod_{j=2}^n C[v_j+\gamma_je_1]\ge\frac{\det C}{C[e_1]}. 
	\end{equation}
Substituting \eqref{bbMB} and \eqref{bbMC} into \eqref{ineqABC}, and using \eqref{bbMA}, we obtain
the desired inequality \eqref{eq:gram}.
\end{proof}

\bigskip
\noindent{\bf AI disclosure:}
The authors proposed adapting their three-point maximum principle \cite{HLT} to the complex Monge-Amp\`ere equation.
Under their direction, Astra (OpenAI) assisted in developing the localisation penalty $P$, including the auxiliary functions $K$
and $N$, deriving and checking the variational inequalities, and establishing the determinant inequality.
Claude (Anthropic) assisted with preliminary calculations involving a different comparison function.
OpenAI tools were also used for language editing, LaTeX formatting and the organisation of the manuscript.
The authors have reviewed the entire manuscript and take sole responsibility for its mathematical content, claims of originality and relation to the existing literature.

\end{document}